\documentclass[a4paper,11pt,reqno]{amsart}
\usepackage[utf8]{inputenc}
\usepackage{amsmath,amssymb,amsthm,color}
\usepackage[margin=2.5cm]{geometry}
\usepackage[hidelinks]{hyperref}

\newtheorem{theorem}{Theorem}[section]
\newtheorem{corollary}[theorem]{Corollary}
\newtheorem{lemma}[theorem]{Lemma}
\newtheorem{proposition}[theorem]{Proposition}
\theoremstyle{definition}
\newtheorem{example}[theorem]{Example}
\theoremstyle{remark}
\newtheorem{remark}[theorem]{Remark}

\newcommand{\Z}{\mathbb{Z}}
\newcommand{\Zm}{\mathbb{Z}_{m}}
\newcommand{\dr}{\mathrm{d}}
\newcommand{\GL}{\mathrm{GL}}
\newcommand{\SL}{\mathrm{SL}}
\newcommand{\Ma}{\mathrm{M}}
\newcommand{\PGL}{\mathrm{PGL}}
\newcommand{\PSL}{\mathrm{PSL}}
\newcommand{\PMa}{\mathrm{PM}}
\DeclareMathOperator{\diag}{diag}
\DeclareMathOperator{\tr}{tr}
\newcommand{\lanran}[1]{\left\langle #1\right\rangle}

\title[Minimum generating sets of matrix groups and monoids]{Minimum generating sets of matrix groups and monoids over finite integer rings}

\begin{document}
\date{December 15, 2026}
\author{THOMAS AIRD}
\address{Department of Mathematics, University of Manchester, Manchester M13 9PL, UK; Heilbronn Institute for Mathematical Research, Bristol, UK.}
\email{Thomas.Aird@manchester.ac.uk}

\begin{abstract}
We determine the ranks (the minimum cardinalities of generating sets) of the ordinary and projective general linear groups and full matrix monoids over $\mathbb{Z}_m = \mathbb{Z}/m\mathbb{Z}$ for $m \geq 2$. 
For $n\geq3$, the general linear and projective general linear groups have ranks $\max\{2,r(m)\}$ and $\max\{2,r_n(m)\}$, respectively, where $r(m)$ is the rank of $\mathbb{Z}_m^{\times}$ and $r_n(m)$ is the rank of the quotient of $\mathbb{Z}_m^{\times}$ by its subgroup of $n$th powers. 
When $n = 2$, both groups have rank $\max\{2,r(m)\}$ for odd $m$ and $\max\{2,r(m)+1\}$ for even $m$.
In each case we construct generating sets of minimum cardinality.
By known results, adjoining one suitable generator for each distinct prime divisor of $m$ to a minimum generating set for the general linear group gives a minimum generating set for the full matrix monoid.
We show that the analogous statement holds for their projective quotients.
Projectivisation preserves rank in even dimensions, but can lower rank by an arbitrarily large amount in every fixed odd dimension at least three.
In particular, for every such dimension and every $k\geq2$, infinitely many odd squarefree moduli give general linear groups with rank $k$ whose projective quotients have rank $2$.
\end{abstract}
\maketitle
\section{Introduction}
\label{sec:Introduction}
Finding generating sets of minimum cardinality is a classical problem in group theory; see, for example, \cite{Hall1936,Steinberg1962,Taylor}. 
More broadly, this problem has also been studied extensively for semigroups and monoids; see \cite{AGens,ASRankOfEndomorphismMonoidPartition,EGens,Gray2014,ZFRanksOfTransformations}.
For a monoid $M$, we say that the minimum cardinality of a monoid generating set of $M$ is the \emph{rank} of $M$, which we denote by $\dr(M)$.

It is well known that a square matrix over a commutative ring is left-invertible if and only if it is right-invertible \cite{ReutenauerStraubing1984}.
Consequently, a product of square matrices is invertible if and only if each factor is invertible, so every generating set for a matrix monoid contains a generating set for its group of units.
Therefore, determining the rank involves finding a generating set of minimum cardinality for the unit group and the minimum number of additional generators needed to generate the whole monoid.

Explicit small generating sets for matrix groups over finite fields have a long history. For example, Taylor \cite{Taylor} gave explicit generating pairs for several families of classical groups, and Waterhouse \cite{Waterhouse} gave two-element generating sets for general linear groups over finite fields and three-element generating sets for the corresponding full matrix monoids.
Explicit generating sets also provide a starting point for studying presentations and the lengths of words representing elements.
For example, for $n\geq3$ and $m\geq2$, Kassabov and Riley \cite{KRCayleyGraphs} study the diameters of Cayley graphs of $\SL_n(\Z_m)$ with respect to a standard two-element generating set, and give algorithms for expressing matrices as short words in these generators.

For matrix monoids, the behaviour of generating sets depends strongly on the coefficient semiring. 
As stated above, the full matrix monoid of dimension at least two over a finite field has rank 3.
However, the ranks of full Boolean matrix monoids grow super-exponentially with the dimension \cite{MinGens}, while the full matrix monoid over the tropical integers is finitely generated if and only if its dimension is at most two \cite{AGens}. 

In this paper, we consider the corresponding generation problems over the rings $\Z_m=\Z/m\Z$ for $m\geq2$.
Unlike the multiplicative group of a finite field, the unit group of $\Z_m$ need not be cyclic. Thus the arithmetic of $m$ becomes essential to the generation problem. We determine the ranks of the general linear groups and full matrix monoids over these rings, and construct generating sets of minimum cardinality.
We also determine the ranks of their projective quotients, obtained by identifying matrices that differ by multiplication by an invertible scalar.

We write $\Ma_n(\Z_m)$ for the full matrix monoid under matrix multiplication, $\GL_n(\Z_m)$ for its group of units, and $\SL_n(\Z_m)$ for its subgroup of matrices with determinant $1$.
We let $\PMa_n(\Z_m)$ and $\PGL_n(\Z_m)$ denote their projective versions, obtained by identifying $A$ and $B$ whenever $A=uB$ for some $u\in\Z_m^{\times}$.
Similarly, we write $\PSL_n(\Z_m)$ for the image of $\SL_n(\Z_m)$ in $\PGL_n(\Z_m)$.

Over $\Zm$, Hivert, Mitchell, Smith, and Wilson \cite[Section~5]{MinGens} showed that adjoining the matrices $\diag(p,1,\ldots,1)$, one for each prime divisor $p$ of $m$, to any generating set of minimum cardinality for $\GL_n(\Zm)$ gives a generating set of minimum cardinality for $\Ma_n(\Zm)$.
Their result determines the minimum number of generators required in addition to the group of units. Thus, to determine the rank of the full matrix monoid, it remains to determine the rank of $\GL_n(\Zm)$.

The determinant map on $\GL_n(\Zm)$ is a surjective homomorphism onto the unit group of $\Zm$, which we denote $\Zm^{\times}$. Hence, the rank of $\Zm^{\times}$ provides a lower bound for the rank of $\GL_n(\Zm)$.
Multiplying a matrix by a unit scalar changes its determinant by an $n$th power. Thus, in the projective group, the determinant induces a surjective homomorphism from \(\PGL_n(\Zm)\) onto $\Z_m^{\times}/(\Z_m^{\times})^n$, where $(\Z_m^{\times})^n$ is the subgroup of $n$th powers. 
In general, $\Zm^{\times}$ and $\Z_m^{\times}/(\Z_m^{\times})^n$ can have arbitrarily high rank, so the same is true for both matrix groups.

Our main generation result shows that, for $n\geq3$, two explicit matrices with any prescribed unit determinants generate a subgroup containing $\SL_n(\Z_m)$. 
Then, additional generators are needed only to generate the determinant quotient and can be chosen to be diagonal matrices. 
This gives generating sets of minimum cardinality for both the ordinary and projective groups.
In dimension two, we require a separate argument because an additional parity obstruction arises when the modulus is even.

These constructions and lower bounds give the following rank formulas.

\begin{theorem}
\label{thm:MainRank}
Let $n,m\geq2$, and define $\delta_{n,m}$ to be $1$ if $n=2$ and $m$ is even, and $0$ otherwise.
Define $r(m)=\dr(\Z_m^{\times})$ and $r_n(m)=\dr\bigl(\Z_m^{\times}/(\Z_m^{\times})^n\bigr)$.
Then
\begin{align*}
    \dr(\GL_n(\Z_m))&=\max\{2,r(m)+\delta_{n,m}\},  
    &&&\dr(\Ma_n(\Z_m))&=\dr(\GL_n(\Z_m))+\omega(m),\\
    \dr(\PGL_n(\Z_m))&=\max\{2,r_n(m)+\delta_{n,m}\}, 
    &&&\dr(\PMa_n(\Z_m))&=\dr(\PGL_n(\Z_m))+\omega(m),
\end{align*}
where $\omega(m)$ is the number of distinct prime divisors of $m$.
In every case, explicit generating sets of minimum cardinality can be constructed.
\end{theorem}

Both $r(m)$ and $r_n(m)$ can be calculated from the prime factorisation of $m$. If $n$ is even, then $r_n(m)=r(m)$, so projectivisation changes neither the rank of the group nor that of the monoid.
However, for every fixed odd $n \geq 3$ and every $k \geq 2$, there are infinitely many odd squarefree integers $m$ with exactly $k$ prime divisors for which the natural map $\SL_n(\Z_m) \to \PGL_n(\Z_m)$ is an isomorphism. For these moduli,
\[
    \dr(\GL_n(\Z_m))=k,\qquad
    \dr(\PGL_n(\Z_m))=\dr(\SL_n(\Z_m))=2.
\]
Note that the corresponding monoid ranks are $2k$ and $k+2$, respectively.
Thus projectivisation can lower both ranks by an arbitrarily large amount in every fixed odd dimension at least three.

We prove the higher-dimensional construction first over prime fields, then over prime-power quotients, and finally over arbitrary moduli.
In dimension two, we instead recover the elementary matrices from two triangular matrices. 
To pass to the projective matrix monoid, we prove that quotienting a finite monoid by a central subgroup of units preserves the relative rank with respect to its unit group.

In Section~\ref{sec:Preliminaries} we establish the notation, describe the unit groups, and prove the lower bounds.
In Section~\ref{sec:Groups} we construct minimum generating sets for the ordinary and projective general linear groups.
In Section~\ref{sec:MatrixMonoids} we deduce the ranks of the corresponding matrix monoids.
Finally, in Section~\ref{sec:Consequences} we give arithmetic formulas and examples, and show that projectivisation can lower rank by an arbitrarily large amount in every fixed odd dimension at least three.

\section{Preliminaries and lower bounds}
\label{sec:Preliminaries}

\subsection{Notation and elementary matrices}
Throughout, we let $n,m\geq2$ unless otherwise specified, and write $U=\Zm^{\times}$ when $m$ is clear from context.
We write $C_d$ for a cyclic group of order $d$ and $\varphi$ for Euler's totient function. 

For a monoid $M$ and $S \subseteq M$, let $\lanran{S}$ denote the smallest submonoid of $M$ containing $S$, that is, \emph{the submonoid generated by} $S$.
Note that, for a finite group, generation as a group and as a monoid coincide, as an element's inverse is a power of that element. 
Recall that the \emph{rank} $\dr(M)$ of a monoid $M$ is the minimum cardinality of a generating set for $M$.
We allow the empty generating set, so the trivial monoid has rank $0$.
A generating set $S$ for $M$ is called a \emph{minimum generating set} if $|S|=\dr(M)$.

For a positive integer $m$, we let $\omega(m)$ be the number of distinct prime divisors of $m$.
When using the prime factorisation of $m$, we write $m=q_1\cdots q_\ell$ where $q_t=p_t^{k_t}$ are prime powers with $p_1<\cdots<p_\ell$, so that $\ell=\omega(m)$. 
The Chinese Remainder Theorem identifies $\Zm$ with $\prod_{t=1}^{\ell}\Z_{q_t}$ and gives the corresponding product decompositions of its matrix monoid and linear groups. 
In particular,
\[
    \Ma_n(\Zm)\cong\prod_{t=1}^{\ell}\Ma_n(\Z_{q_t}), \qquad
    \GL_n(\Zm)\cong\prod_{t=1}^{\ell}\GL_n(\Z_{q_t}), \qquad
    \SL_n(\Zm)\cong\prod_{t=1}^{\ell}\SL_n(\Z_{q_t}).
\]
We write $A|_{q_t}$ for the $q_t$-component of a matrix $A$.
More generally, for $r=q_{i_1}\cdots q_{i_k}$, we write $A|_r$ for the matrix obtained by reducing the entries of $A$ modulo $r$.
A matrix is \emph{supported} in a collection of components if it is the identity in every other component. 

Let $e_{ij}$ be the matrix with a $1$ in position $(i,j)$ and zeros elsewhere. For $i \neq j$ and $a \in \Zm$, let
\[
    E_{ij}(a)=I_n+ae_{ij},\qquad E_{ij}=E_{ij}(1).
\]
We refer to these as \emph{elementary matrices}. They have determinant $1$ and satisfy
\[
    E_{ij}(a)E_{ij}(b)=E_{ij}(a+b),\qquad
    E_{ij}(a)^{-1}=E_{ij}(-a).
\]
If $d \equiv a \pmod{m}$, then $E_{ij}(a)=E_{ij}^d$.
Using $[A,B]=ABA^{-1}B^{-1}$ for our commutator convention, a simple calculation gives that, for distinct $i,j,k$, 
\begin{equation}
\label{eq:ElementaryCommutator}
    [E_{ij}(a),E_{jk}(b)]=E_{ik}(ab).
\end{equation}
For a group $H$, we write $[H,H]$ for the \emph{derived subgroup} of $H$, that is, the subgroup generated by the commutators of $H$, and we call $H$ \emph{perfect} if $[H,H]=H$.

For $c\in U$, let $P(c)$ be the matrix with entry $1$ in position $(i,i+1)$ for $1\leq i<n$, entry $c$ in position $(n,1)$, and zeros elsewhere. Note that $\det P(c)=(-1)^{n-1}c$.

Let $C=\{uI_n:u\in U\}$. We define the projective group and projective monoid by
\[
    \PGL_n(\Zm)=\GL_n(\Zm)/C,\qquad
    \PMa_n(\Zm)=\Ma_n(\Zm)/{\sim},
\]
where ${\sim}$ is the congruence defined by $A\sim B$ if $A=uB$ for some $u\in U$. We remark that $\sim$ is a monoid congruence, since scalar matrices are central.
For more information on taking the quotient of a monoid by a congruence, see \cite[Section~1.5]{Howie}. 
For a matrix $A$ we write $[A]$ for its projective class.
Recall that $\PSL_n(\Zm)$ denotes the image of $\SL_n(\Zm)$ in $\PGL_n(\Zm)$, and note that
\[
    \PSL_n(\Zm)\cong
    \SL_n(\Zm)/\{uI_n:u\in U,\ u^n=1\}.
\]

We now record some facts about elementary matrices that we require for the generation arguments.

\begin{lemma}
\label{lem:ElementaryGeneration}
For $n,m \geq 2$, the matrices $E_{ij}$, for $i\neq j$, generate $\SL_n(\Zm)$.
Moreover, $\SL_n(\Zm)$ is perfect when $n\geq3$.
\end{lemma}
\begin{proof}
Since $\Zm$ is a commutative semilocal ring, $\SL_n(\Zm)$ is generated by elementary matrices; see the proof of \cite[Lemma~III.1.4]{Weibel2013}.
Let $a\in\Zm$ and choose an integer $b$ with $b\equiv a\pmod m$.
Then $E_{ij}(a)=E_{ij}^b$ for all $i\neq j$.
Thus the matrices $E_{ij}$ generate $\SL_n(\Zm)$.
If $n\geq3$, choose $k$ distinct from $i$ and $j$. Then
\eqref{eq:ElementaryCommutator} gives
\[
    E_{ij}=[E_{ik},E_{kj}].
\]
Thus every generator belongs to the derived subgroup, proving
perfectness.
\end{proof}

We recall the following classical generating sets for $\SL_n(\Zm)$ and record that they are also minimum generating sets for $\PSL_n(\Zm)$ after projectivisation.
\begin{corollary}
\label{cor:RankOfSLandPSL}
For all $n,m\geq2$,
\[
    \dr(\SL_n(\Zm))=\dr(\PSL_n(\Zm))=2.
\]
In particular, $\{E_{12},E_{21}\}$ is a minimum generating set for $\SL_2(\Zm)$, and $\{E_{12},P((-1)^{n-1})\}$ is a minimum generating set for $\SL_n(\Zm)$ with $n \geq 3$.
Their projective classes are minimum generating sets for $\PSL_n(\Zm)$.
\end{corollary}

\begin{proof}
For $n=2$, Lemma~\ref{lem:ElementaryGeneration} shows that $E_{12}$ and $E_{21}$ generate $\SL_2(\Zm)$.
For $n\geq3$, $E_{12}$ and $P((-1)^{n-1})$ generate $\SL_n(\Zm)$ by \cite[Theorem~1.1]{KRCayleyGraphs}. 
Since the natural homomorphism $\SL_n(\Zm)\to\PSL_n(\Zm)$ is surjective, their projective classes generate $\PSL_n(\Zm)$. 
Thus both groups have rank at most $2$.

For the reverse inequality, we show that $\PSL_n(\Zm)$ is nonabelian.
Consider the matrices $E_{12}E_{21}$ and $E_{21}E_{12}$.
A simple calculation shows that they both have $(1,2)$-entry $1$, but their $(1,1)$-entries differ, so neither is a unit scalar multiple of the other. Thus, $[E_{12}]$ and $[E_{21}]$ do not commute. 
Hence $\PSL_n(\Zm)$, and therefore $\SL_n(\Zm)$, are nonabelian. Thus, both groups have rank $2$, and the stated generating sets have the minimum possible cardinality.
\end{proof}

\subsection{Unit groups}
\label{sec:Units}

We first determine the rank of $U=\Z_m^{\times} \cong \GL_1(\Z_m)$, and then the rank of $U/U^n$, the quotient that occurs in the projective determinant. Recall the following definitions:
\[
        U^n=\{u^n:u\in U\}, \qquad r(m)=\dr(U),\qquad r_n(m)=\dr(U/U^n).
\]
Note that $U^n$ is a normal subgroup as $U$ is abelian.

We recall a standard consequence of the structure theorem for
finite abelian groups; see \cite[Theorem~6.45 and Exercises~6.50--6.51]{Shoup2008}.
If $A\cong\prod_{j=1}^{s}C_{d_j}$, then
\begin{equation}
\label{eq:FiniteAbelianRank}
    \dr(A)=\max_{p\text{ prime}}
        \bigl|\{j:p\mid d_j\}\bigr|.
\end{equation}
In particular, if every $d_j$ is even, then $\dr(A)=s$.
The formula also holds for the empty product.

\begin{proposition} \label{prop:UnitRanks}
Let $m\geq2$ and $U = \Z_m^\times$. Then
\begin{equation} \label{eq:UnitRank}
    r(m)=
    \begin{cases}
        \omega(m)+1&\text{if }8\mid m,\\
        \omega(m)&\text{if }2\nmid m\text{ or }(4\mid m\text{ and }8\nmid m),\\
        \omega(m)-1&\text{if }2\mid m\text{ and }4\nmid m.
    \end{cases}
\end{equation}
Moreover, $U\cong\prod_{j=1}^{r(m)}C_{d_j}$ with every $d_j$ even. The product is empty when $m=2$.
\end{proposition}

\begin{proof}
For an odd prime $p$, we have $\Z_{p^k}^{\times}\cong C_{p^{k-1}(p-1)}$; see \cite[Theorem~7.28]{Shoup2008}.
For powers of $2$, the decomposition is
\[ \Z_{2^k}^{\times}\cong
    \begin{cases}
        C_1&\text{if }k=1,\\
        C_2&\text{if }k=2,\\
        C_2\times C_{2^{k-2}}&\text{if }k\geq3.
    \end{cases} \] 
By the Chinese Remainder Theorem $U$ is the product of $\Z_{p^k}^\times$ for each prime power $p^k$ dividing $m$ with $p^{k+1} \nmid m$. 
Thus, every odd-prime component contributes one nontrivial cyclic factor of even order. When $m$ is even, the $2$-power component contributes zero, one, or two such factors, according as $k=1$, $k=2$, or $k\geq3$, where $2^k$ is the largest power of $2$ dividing $m$.

Let $s$ be the total number of these factors, and note that $s$ is exactly the right-hand side of \eqref{eq:UnitRank}. 
Therefore, there exist even $d_1,\dots,d_s$ such that  
\[
    U\cong\prod_{j=1}^{s}C_{d_j}.
\]
Since every $d_j$ is even, \eqref{eq:FiniteAbelianRank} gives $\dr(U)=s$, proving \eqref{eq:UnitRank}.
When $m=2$, the product is empty and both sides are zero.
\end{proof}

A minimum generating set for $U=\Zm^\times$ can be chosen explicitly. 
In particular, take a primitive root in each odd-prime-power component and, in the $2$-power component, take $-1$ when $4\mid m$, and also $5$ when $8\mid m$; see \cite[proof of Theorem~7.28, p.~205]{Shoup2008}.
Lift each generator to a unit of $U$ with value $1$ in every other component. The resulting $r(m)$ units form a minimum generating set for $U$.

\begin{proposition} \label{prop:ProjectiveUnitRank}
Let $n,m \geq 2$ and $U = \Z_m^\times$, and use the decomposition
$U\cong\prod_{j=1}^{r(m)}C_{d_j}$ from
Proposition~\ref{prop:UnitRanks}. Then,
\begin{equation}
\label{eq:PowerQuotient}
    U/U^n\cong\prod_{j=1}^{r(m)}C_{\gcd(d_j,n)}.
\end{equation}
Consequently,
\[
    r_n(m)=\max_{\substack{q\mid n\\q\text{ prime}}}
                         |\{j:q\mid d_j\}|.
\]
\end{proposition}
\begin{proof}
The quotient of $C_d$ by its subgroup of $n$th powers is cyclic of order $\gcd(d,n)$; see \cite[Theorems~6.35--6.36]{Shoup2008}.
Applying this coordinatewise proves \eqref{eq:PowerQuotient}.
Now \eqref{eq:FiniteAbelianRank} gives
\[
    r_n(m) = \dr(U/U^n) =\max_{q\text{ prime}}
        \bigl|\{j:q\mid\gcd(d_j,n)\}\bigr| =\max_{\substack{q\mid n\\q\text{ prime}}} \bigl|\{j:q\mid d_j\}\bigr|. \qedhere
\]
\end{proof}

\begin{remark} \label{rem:EvenRankProjective}
    Every $d_j$ is divisible by $2$ so, if $n$ is even, then Proposition~\ref{prop:ProjectiveUnitRank} gives $r_n(m)=r(m)$.
    We give a formula directly in terms of the prime divisors of $m$ in Section~\ref{sec:Consequences}.
\end{remark}

\subsection{Determinant quotients and lower bounds}

We now consider the determinant maps on $\GL_n(\Zm)$ and $\PGL_n(\Zm)$. These give lower bounds for their ranks and criteria for a subgroup containing $\SL_n(\Zm)$ or $\PSL_n(\Zm)$, respectively, to be the whole group.
We recall the standard exact sequences and include a proof for completeness.
\begin{lemma} \label{lem:ProjectiveDeterminant}
There are exact sequences of groups
\begin{align*}
    1\longrightarrow\SL_n(\Zm)&\longrightarrow\GL_n(\Zm)
                 \xrightarrow{\ \det\ }U\longrightarrow1,\\
    1\longrightarrow\PSL_n(\Zm)&\longrightarrow\PGL_n(\Zm)
                 \xrightarrow{\ \overline{\det}\ }U/U^n
                 \longrightarrow1,
\end{align*}
where $\overline{\det}([A])=\det(A)U^n$.
\end{lemma}
\begin{proof}
The ordinary determinant is surjective because $\det(\diag(u,1,\ldots,1))=u$ for every $u\in U$, and its kernel is $\SL_n(\Zm)$ by definition.

For the projective map, observe that $\det(vA)=v^n\det(A)$ for every $v\in U$. Thus multiplying by a unit scalar does not change the class of the determinant in $U/U^n$, so $\overline{\det}$ is well defined. 
Note that the map is surjective as $\overline{\det}([\diag(u,1,\ldots,1)])=uU^n$ for each $u \in U$. 
From the definition of $\PSL_n(\Zm)$, the kernel contains $\PSL_n(\Zm)$. Conversely, if $\det(A)=v^n$, then $v^{-1}A$ has determinant $1$ and represents $[A]$. Hence the kernel is exactly $\PSL_n(\Zm)$.
\end{proof}

We will use the following consequence of either exact sequence. 
If $\pi:G\to Q$ is one of the displayed quotient maps and $H\leq G$ contains its kernel, then
\begin{equation}
\label{eq:DeterminantCriterion}
    H=\pi^{-1}(\pi(H)).
\end{equation}
Indeed, if $x\in G$ and $\pi(x)=\pi(h)$ for some $h\in H$, then $xh^{-1}\in\ker\pi\subseteq H$, so $x\in H$. 
Thus, to generate $G$, it suffices to generate the kernel of $\pi$ and the corresponding determinant quotient.

Finally, we remark that if $n\geq3$ and $\SL_n(\Zm)\subseteq H\leq\GL_n(\Zm)$, then
\begin{equation}
\label{eq:DerivedSpecialLinear}
    [H,H]=\SL_n(\Zm).
\end{equation}
The inclusion from left to right holds because every commutator has determinant $1$. The reverse inclusion follows from the perfectness of $\SL_n(\Zm)$, as $\SL_n(\Zm)=[\SL_n(\Zm),\SL_n(\Zm)]\subseteq[H,H]$.

\begin{lemma} \label{lem:DeterminantBounds}
Let $n,m \geq 2$. Then,
\begin{align*}
    \dr(\GL_n(\Zm))&\geq\max\{2,r(m)+\delta_{n,m}\},\\
    \dr(\PGL_n(\Zm))&\geq\max\{2,r_n(m)+\delta_{n,m}\},
\end{align*}
where $\delta_{n,m}=1$ if $n=2$ and $m$ is even, and $\delta_{n,m}=0$ otherwise. 
\end{lemma}

\begin{proof}
Every generating set maps to a generating set under a surjective
homomorphism. The determinant maps therefore give lower bounds
$r(m)$ and $r_n(m)$ for the two groups. Both groups also require at
least two generators, since they are nonabelian. This proves the
bounds unless $n=2$ and $m$ is even.

So suppose $n = 2$ and $m$ is even, and let $\varepsilon(A)\in C_2$ be the parity of the permutation induced by $A\bmod2$ on the four vectors of $\Z_2^2$. 
Here $C_2=\{0,1\}$ is written additively. 
Now, consider the map
\[
    \psi:\GL_2(\Zm)\longrightarrow U\times C_2,
    \qquad A\longmapsto(\det(A),\varepsilon(A)).
\]
This is a homomorphism, since both coordinates are homomorphisms.
To see that $\psi$ is surjective, note that every unit $u$ is odd, so $\diag(u,1)$ reduces to the identity modulo $2$ and $\psi(\diag(u,1))=(u,0)$. Moreover, $E_{12}$ fixes $(0,0)^T$ and
$(1,0)^T$ and interchanges $(0,1)^T$ and $(1,1)^T$ modulo $2$.
So, $\psi(E_{12})=(1,1)$. 
Thus, $\psi(\diag(u,1)E_{12} ) = (u,1)$, and hence, $\psi$ is surjective.

Note that any unit scalar matrix reduces to the identity modulo $2$, so the homomorphism $\varepsilon$ remains well defined when applied to projective classes. Hence, by replacing $\det$ with $\overline{\det}$ in the construction above, we obtain a well-defined surjection
\[
    \PGL_2(\Zm)\longrightarrow (U/U^2)\times C_2,
    \qquad [A]\longmapsto (\overline{\det}([A]),\varepsilon(A))= (\det(A)U^2,\varepsilon(A)).
\]
By Proposition~\ref{prop:UnitRanks} and \eqref{eq:FiniteAbelianRank},
\[
    \dr(U\times C_2) =\dr((U/U^2)\times C_2) =r(m)+1.
\]
By Remark~\ref{rem:EvenRankProjective}, $r_2(m)=r(m)$, so the two surjections give the required bounds.
\end{proof}

\begin{remark}
For any prime divisor $p$ of $m$, let $\varepsilon_p(A)\in C_2$ be the parity of the permutation induced by $A\bmod p$ on the nonzero vectors of $\Z_p^n$. Then
\[
    \psi_p:\GL_n(\Zm)\longrightarrow U\times C_2,
    \qquad A\longmapsto(\det(A),\varepsilon_p(A))
\]
is a homomorphism. In the proof of Lemma~\ref{lem:DeterminantBounds} we showed that this homomorphism is surjective if $n = p = 2$. In fact, this is the only case in which the homomorphism is surjective.

Indeed, by \cite[Theorem~6.1(a),(c)]{BrunyateClark2015}, the parity factors through the determinant for odd $p$, and is trivial when both $p=2$ and $n \geq 3$.
Thus $\psi_p$ is not surjective in these cases and gives no improvement on the determinant lower bound.
\end{remark}

\section{General linear groups and their projective quotients}
\label{sec:Groups}
We now focus on constructing minimum generating sets for $\GL_n(\Zm)$ and $\PGL_n(\Zm)$. We first consider $n \geq 3$, and then give a separate construction for $n = 2$.

\subsection{Higher dimensions}
The following proposition is the main generation result. Once it is proved, both rank formulas follow by choosing the determinants and adjoining suitable diagonal matrices.

\begin{proposition}
\label{lem:CyclicDiagonalGeneration}
For $n\geq3$ and $m \geq 2$, let $U=\Z_m^{\times}$ and $u,v\in U$. Define the matrices
\[
    X=E_{12}\cdot \diag(1,\ldots,1,u),\qquad Y=P(v).
\]
Then $\lanran{X,Y}$ contains $\SL_n(\Zm)$. More precisely,
\[
    \lanran{X,Y}
      =\{A\in\GL_n(\Zm):\det(A)\in\lanran{u,(-1)^{n-1}v}\}.
\]
\end{proposition}

\begin{proof}
Write $H=\lanran{X,Y}$. Since $\det(H)=\lanran{u,(-1)^{n-1}v}$, by \eqref{eq:DeterminantCriterion} it suffices to prove that $\SL_n(\Zm)\subseteq H$. 
We prove this first for prime moduli, then for prime powers, and finally for products of prime powers.
Since $n \geq 3$, the two factors of $X$ commute, so the following power formula holds.
\begin{equation}
\label{eq:CyclicDiagonalPower}
    X^d=E_{12}(d)\diag(1,\ldots,1,u^d).
\end{equation}

\smallskip
\noindent\emph{Step 1: prime moduli.}
Suppose that $m=p$ is prime, and let $d$ be the order of $u$ in
$\Z_p^{\times}$. Then $X^d=E_{12}(d)$. Since $d\mid p-1$, the parameter $d$ is nonzero modulo $p$, so a power of $X^d$ is $E_{12}$.

Successive conjugations of $E_{12}$ by $Y^{-1}$ give
\[
    E_{12},E_{23},\ldots,E_{n-1,n}, \text{ and } E_{n1}(v).
\]
We can take a power of the last matrix to obtain $E_{n1}$, since $v$ is a unit.

For any distinct $i,j$, follow the directed cycle
\[
    1\rightarrow 2 \rightarrow \cdots \rightarrow n\rightarrow1
\]
from $i$ to $j$ without repeating a vertex.
If this path has one edge, then $E_{ij}$ is already among the matrices obtained above. Otherwise, successive applications of \eqref{eq:ElementaryCommutator} along the path give $E_{ij}$.
Hence $\SL_n(\Z_p)\subseteq H$ by Lemma~\ref{lem:ElementaryGeneration}.

\smallskip
\noindent\emph{Step 2: prime power moduli.}
We prove this case by induction. Suppose that $m=p^k$, where $p$ is prime and $k\geq2$, and assume the result for $p^{k-1}$. 
Let
\[
    \rho:\GL_n(\Z_{p^k})\longrightarrow\GL_n(\Z_{p^{k-1}})
\]
be reduction modulo $p^{k-1}$, and define
\[
    K=\ker\bigl(\rho|_{\SL_n(\Z_{p^k})}\bigr).
\]
To prove $\SL_n(\Z_{p^k}) \subseteq H $, we establish two facts: every element of $\SL_n(\Z_{p^{k-1}})$ has a lift in $H\cap \SL_n(\Z_{p^k})$, and $K \subseteq H$.

\smallskip
\noindent\emph{Determinant-one lifts.}
By induction, $\rho(H)$ contains $\SL_n(\Z_{p^{k-1}})$.
Note that an arbitrary lift from $H$ of a determinant-one matrix need not itself have determinant $1$. 
So, to obtain lifts with the correct determinant, we pass to the derived subgroup. Applying \eqref{eq:DerivedSpecialLinear} gives
\[
    \rho([H,H])
       =[\rho(H),\rho(H)]
       =\SL_n(\Z_{p^{k-1}}).
\]
Every element of $[H,H]$ has determinant $1$ and is contained in $H$, so every element of $\SL_n(\Z_{p^{k-1}})$ has a lift in $H\cap\SL_n(\Z_{p^k})$.

\smallskip
\noindent\emph{Generating the kernel.}
Let $s=p^{k-1}$. Since $k\geq2$, we have $ps=s^2=0$ in
$\Z_{p^k}$. Consequently, for all $B,C\in\Ma_n(\Z_{p^k})$,
\[
    (I_n+sB)(I_n+sC)=I_n+s(B+C).
\]
Moreover, in the permutation expansion of $\det(I_n+sB)$, every non-identity permutation moves at least two indices.
Its term therefore contains at least two off-diagonal entries, each divisible by $s$, and hence vanishes. Thus
\[
    \det(I_n+sB)
      =\prod_{i=1}^n(1+sB_{ii})
      =1+s \cdot \tr(B),
\]
where the final equality holds because $s^2=0$.
It follows that
\[
    K=\{I_n+sB:B\in\Ma_n(\Z_{p^k}),
                    \ \tr(B)\equiv0\pmod p\}.
\]

These equalities give an explicit generating set for $K$.
The matrices $E_{ij}(s)$, with $i\neq j$, supply the off-diagonal entries, while the matrices
\[
    D_i=I_n+s(e_{ii}-e_{nn}),
    \qquad 1\leq i<n,
\]
supply the diagonal entries subject to the trace condition.
More precisely, for $I_n+sB\in K$, choose integers $b_{ij}$ such that $b_{ij} \equiv B_{ij}$ modulo $p$. Then
\[
    I_n+sB
       =\left(\prod_{i\neq j}E_{ij}(s)^{b_{ij}}\right)
          \left(\prod_{i=1}^{n-1}D_i^{b_{ii}}\right).
\]
The final diagonal entry agrees because $\sum_i b_{ii}\equiv0\pmod p$, and the order of the factors does not matter because $s^2=0$.

It remains to show that these generators lie in $H$.
Euler's theorem and \eqref{eq:CyclicDiagonalPower} give
\[
    X^{\varphi(p^k)}
       =E_{12}\bigl(s(p-1)\bigr)
       =E_{12}(-s),
\]
so $E_{12}(s)\in H$.

By Step~1, the reduction of $H$ modulo $p$ contains $\SL_n(\Z_p)$.
For each $i\neq j$, choose a signed permutation matrix $\overline{Q}\in\SL_n(\Z_p)$ satisfying $\overline{Q}_{i1} = \overline{Q}_{j2} = 1$. Then
\[
    \overline{Q}e_{12}\overline{Q}^{-1}=e_{ij}.
\]
Such a matrix exists as $n \geq 3$, so we can use a third entry to adjust the determinant.

Now, choose $Q\in H$ whose reduction modulo $p$ is $\overline{Q}$. Then
\[
    Qe_{12}Q^{-1}\equiv e_{ij}\pmod p.
\]
Since $ps=0$, it follows that
\[
    QE_{12}(s)Q^{-1}=I_n+sQe_{12}Q^{-1}=E_{ij}(s).
\]
Thus every $E_{ij}(s)$ with $i\neq j$ belongs to $H$.

Finally, for each $1\leq i<n$, choose $h_i\in H$ such that
\[
    h_i\equiv E_{in}\pmod p.
\]
The existence of such $h_i$ again follows from Step~1. Direct multiplication then gives
\[
    h_iE_{ni}(s)h_i^{-1}
       =I_n+s(e_{ni}+e_{ii}-e_{nn}-e_{in}).
\]
Using $s^2=0$ once more, we obtain
\[
    h_iE_{ni}(s)h_i^{-1}E_{ni}(-s)E_{in}(s)
       =I_n+s(e_{ii}-e_{nn})
       =D_i.
\]
Every factor on the left lies in $H$, so $D_i\in H$.
Thus all the generators of $K$ lie in $H$, and hence $K\subseteq H$.

Now let $A\in\SL_n(\Z_{p^k})$. By the determinant-one lifting argument, there exists $h\in H\cap\SL_n(\Z_{p^k})$ with $\rho(h)=\rho(A)$. Thus,
\[
    Ah^{-1}\in K\subseteq H,
\]
and therefore $A\in H$. This completes the induction on $k$.

\smallskip
\noindent\emph{Step 3: products of prime powers.}
We induct on $\ell=\omega(m)$, with the prime-power case providing the base case. Suppose that $\ell\geq2$, and let
\[
    m = q_1\cdots q_\ell, \quad r=q_1\cdots q_{\ell-1}, \quad q_t = p_t^{k_t}
\]
for primes $p_1 < \cdots < p_\ell$.
Every prime divisor of $r\varphi(r)$ is strictly smaller than $p_\ell$, so $r\varphi(r)$ and $q_\ell$ are coprime.
By the Chinese Remainder Theorem, there exists a positive integer $N$ such that
\[
    N\equiv0\pmod{r\varphi(r)},
    \qquad
    N\equiv1\pmod{q_\ell}.
\]
Let $J=\lanran{X^N,Y}\leq H$.

We now show that $J$ contains the copy of $\SL_n(\Z_{q_\ell})$ supported in the final component.
Since $r\mid N$ and $\varphi(r)\mid N$, by \eqref{eq:CyclicDiagonalPower}, it follows that
\[
    X^N|_r=I_n.
\]
Moreover, as $N\equiv1\pmod{q_\ell}$, we obtain that
\[
    X^N|_{q_\ell}
       =E_{12}\diag(1,\ldots,1,u^N),
\]
where the entries on the right are interpreted modulo $q_\ell$.
The prime-power case, applied with $u^N$ in place of $u$, therefore shows that
\[
    \SL_n(\Z_{q_\ell})\subseteq J|_{q_\ell}.
\]
Note that $J|_r$ is generated by $Y|_r$, as $X^N|_r$ is the identity. Thus, $J|_r$ is abelian, and hence, $[J,J]|_r=\{I_n\}$. 
In the last component, \eqref{eq:DerivedSpecialLinear} gives
\[
    [J,J]|_{q_\ell}
       =[J|_{q_\ell},J|_{q_\ell}]
       =\SL_n(\Z_{q_\ell}).
\]
For the remainder of the proof, we write $(A,B)$ to denote the matrix $M$ with $M|_{r} = A$ and $M|_{q_\ell} = B$.
Thus, $[J,J]$ is the subgroup $\{I_n\}\times\SL_n(\Z_{q_\ell})$ consisting of the matrices
\[ (I_n,B) \text{ for } B \in \SL_n(\Z_{q_\ell}).\]
Note that, in particular, this subgroup lies in $H$. 

Now, by induction, the image of $H$ modulo $r$ contains $\SL_n(\Z_r)$.
So, by applying \eqref{eq:DerivedSpecialLinear} again we obtain that
\[
    [H,H]|_r=\SL_n(\Z_r).
\]
Hence, for each $A\in\SL_n(\Z_r)$, there is some $B \in \SL_n(\Z_{q_\ell})$ such that $(A,B) \in[H,H]$, as commutators have determinant $1$.
We have already shown that $(I_n,B^{-1}) \in H$. Therefore,
\[
    (A,B)(I_n,B^{-1})=(A,I_n)\in H.
\]
Thus $H$ contains both supported factors and hence contains
\[
    \SL_n(\Z_r)\times\SL_n(\Z_{q_\ell})
       \cong\SL_n(\Zm).
\]
This completes the induction and the proof.
\end{proof}

The proposition allows us to prescribe the determinants of two matrices generating a subgroup containing $\SL_n(\Zm)$. 
Any further determinants needed to generate $U$, or determinant classes needed to generate $U/U^n$, can be supplied by diagonal matrices.

\begin{theorem}
\label{thm:RankOfGLn}
Let $n\geq3$ and $m\geq2$. For units $u_1,\ldots,u_s \in U = \Zm^\times$, where $s\geq2$, define
\begin{equation}
\label{eq:HigherGenerators}
\begin{split}
    X&=E_{12}\diag(1,\ldots,1,u_1),\qquad
    Y=P((-1)^{n-1}u_2),\\
    Z_i&=\diag(1,\ldots,1,u_i)\qquad(3\leq i\leq s).
\end{split}
\end{equation}

If $s=\max\{2,r(m)\}$ and $u_1,\ldots,u_s$ generate $U$, then $X,Y,Z_3,\ldots,Z_s$ form a minimum generating set for $\GL_n(\Z_m)$.

If $s=\max\{2,r_n(m)\}$ and $u_1U^n,\ldots,u_sU^n$ generate $U/U^n$, then $[X],[Y],[Z_3],\ldots,[Z_s]$ form a minimum generating set for $\PGL_n(\Z_m)$. Consequently,
\[
    \dr(\GL_n(\Z_m))=\max\{2,r(m)\},\qquad
    \dr(\PGL_n(\Z_m))=\max\{2,r_n(m)\}.
\]
\end{theorem}

\begin{proof}
By Proposition~\ref{lem:CyclicDiagonalGeneration},
$\lanran{X,Y}$ contains $\SL_n(\Zm)$. Moreover, the determinants of the matrices are
\[
    \det(X)=u_1,\qquad \det(Y)=u_2,\qquad
    \det(Z_i)=u_i\quad(3\leq i\leq s).
\]
Since these determinants generate $U$, \eqref{eq:DeterminantCriterion} shows that the displayed
matrices generate $\GL_n(\Zm)$.

For $\PGL_n(\Zm)$, the subgroup generated by $[X],[Y],[Z_3],\ldots,[Z_s]$ contains $\PSL_n(\Zm)$ since it contains the projective image of $\lanran{X,Y}$.
The projective determinants of these generators are $u_1U^n,\ldots,u_sU^n$, which generate $U/U^n$ by assumption. 
Thus these classes generate $\PGL_n(\Zm)$ by \eqref{eq:DeterminantCriterion}.

In both cases the constructed generating set has $s$ elements, while Lemma~\ref{lem:DeterminantBounds} gives the lower bound of $s$. Thus, the generating sets attain the minimum cardinality and the given formulas for the rank hold.
\end{proof}

When $m$ is a prime power or twice an odd prime power, the generating set can be written in a simpler form.

\begin{corollary}
Let $n\geq3$ and $k\geq1$. A minimum generating set for $\GL_n(\Z_{2^k})$ is
\[ \{E_{12}\diag(1,\ldots,1,5), P((-1)^n)\}. \]
If $p$ is an odd prime and $m=p^k$ or $m=2p^k$, let $u$ be a generator of the cyclic group $\Z_m^{\times}$. 
A minimum generating set for $\GL_n(\Z_m)$ is then
\[ \{E_{12},P((-1)^{n-1}u)\}. \]
The projective images of these sets are also minimum generating sets for the corresponding projective general linear groups.
\end{corollary}

\begin{proof}
Modulo $2^k$, the first pair has determinants $5$ and $-1$, which generate $\Z_{2^k}^{\times}$ for every $k\geq1$. 
The second has determinants $1$ and $u$. 
In both cases, Proposition~\ref{lem:CyclicDiagonalGeneration} gives generation of the ordinary group, and projecting gives generation of the projective group. 
Both groups are nonabelian, so the generating sets attain the minimum cardinality possible.
\end{proof}

\subsection{Dimension two}
\label{sec:DimensionTwo}
We begin by showing that we can express $E_{21}$ as a product involving $E_{12}$ and a particular lower triangular matrix.  For $b\in U$, let
\[
    \diag(b,1) = \begin{pmatrix}b&0\\0&1\end{pmatrix},\qquad
    L(b)=\begin{pmatrix}b&0\\1&1\end{pmatrix}.
\]
Then, direct multiplication gives that
\begin{equation}
\label{eq:LowerRecovery}
    E_{12}(-b)L(b)E_{12}(-b)L(b)^{-1}E_{12}(b)=E_{21}.
\end{equation}
Now, note that every factor on the left is a power of either $E_{12}$ or $L(b)$. Thus, any subgroup containing $E_{12}$ and $L(b)$ also contains $E_{21}$. Moreover, we can then deduce that it contains $\diag(b,1)=L(b)E_{21}^{-1}$ as well.

\begin{lemma}
\label{lem:2by2Gen}
Suppose that $m = q_1\cdots q_\ell$ is odd, where $q_t=p_t^{k_t}$ for primes $p_1<\cdots<p_\ell$.
Choose $a,b\in U$ such that $a$ is a primitive root modulo $q_1$, and
$a\equiv1\pmod{q_t}$ for $t>1$, and $b\equiv1\pmod{q_1}$. Then
\[
    X=\begin{pmatrix}
    a & 1\\
    0 & 1
    \end{pmatrix},\qquad Y=L(b) = \begin{pmatrix}
        b & 0 \\
        1 & 1
    \end{pmatrix}
\]
generate a subgroup containing $\SL_2(\Zm)$.
\end{lemma}

\begin{proof}
Let $H=\lanran{X,Y}$. By Lemma~\ref{lem:ElementaryGeneration} and \eqref{eq:LowerRecovery}, it suffices to show that $E_{12}\in H$. Let $q=q_1$, and choose $e\in \Zm$ such that
\[
    e\equiv1\pmod q,\qquad e\equiv0\pmod{q_t}\quad(t>1).
\]
Consider $E_{12}(e)$ and $E_{12}(1-e)$. The matrix $E_{12}(e)$ is supported in the first component where it equals $E_{12}$. The matrix $E_{12}(1-e)$ equals $I_2$ in the first component and equals $E_{12}$ in every other component.
To generate $E_{12}$, we aim to construct these two matrices separately.

\smallskip
\noindent\emph{Step 1: constructing $E_{12}(1-e)$.}
Suppose $\ell \geq 2$, and let $N=q\varphi(q)$ and $r = m/q$. Every prime divisor of $N$ is at most $p_1$, so $\gcd(N,r)=1$. Thus, we can choose an integer $w$ satisfying
\[
    w\equiv0\pmod N,\qquad w\equiv1\pmod{r}.
\]
Since $a^{\varphi(q)} =1$ it follows that the diagonal entries of $X^{\varphi(q)}|_q$ are $1$, and hence, $X^{q\varphi(q)}|_q = I_2$. 
Similarly, since the diagonal entries of $X$ are $1$ in every other component, $X^r$ equals $I_2$ in every other component. Thus, by our choice of $w$,
\[
    X^w=E_{12}(1-e)\in H.
\]
Now we multiply $X$ by the inverse of $E_{12}(1-e)$, and define
\[
    x=XE_{12}(e-1)\in H.
\]
Then $x$ is supported only in the $q$ component where  $x|_q=X|_q$.
If $\ell=1$, this step is unnecessary, so we just take $e=1$ and $x=X$.

\smallskip
\noindent\emph{Step 2: constructing $E_{12}(e)$.}
All scalar calculations in this step are modulo $q$. Now, let $\alpha=a|_q$, and choose an integer $t$ for which
\[
    t,\quad\alpha+t,\quad\alpha+t+1
\]
are units. 
First suppose $p_1\geq5$. Then, $1$, $2$, $3$ are all units, and at most one of $\alpha + 1, \dots, \alpha + 4$ is not a unit. Hence, we can take $t$ to be one of $1$, $2$, or $3$.
If $p_1=3$, then $\alpha\equiv2\pmod3$, since $\alpha$ is a
primitive root, and $t=2$ works.

Choose an integer $\beta$ with $\beta\equiv-t(\alpha+t)^{-1}\pmod q$, and let $S=Y^\beta XY^t$.
Since $Y|_q=E_{21}$, we have
\[
    S|_q=
    \begin{pmatrix}
        \alpha+t&1\\
        \beta(\alpha+t)+t&\beta+1
    \end{pmatrix}
    =\begin{pmatrix}
        \alpha+t&1\\0&\alpha(\alpha+t)^{-1}
    \end{pmatrix},
\]
where equality follows from the choice of $\beta$.
Computing its commutator with $x$ gives
\[
    [S,x]|_q=E_{12}(\gamma),\qquad
    \gamma=t(\alpha+t+1)\alpha^{-1}.
\]
Note that, as $x$ is supported only in the $q$-component, so is $[S,x]$. Moreover, $\gamma$ is a unit modulo $q$ by our choice of $t$.
Choosing an integer $v$ with $v\gamma\equiv1\pmod q$ therefore gives
\[  [S,x]^v=E_{12}(e)\in H. \]
Thus, we have shown that $E_{12}(e)$ and $E_{12}(1-e)$ are contained in $H$, and hence,
\[E_{12}=E_{12}(e)E_{12}(1-e)\in H.\] 
Finally, by \eqref{eq:LowerRecovery}, $E_{21}\in H$, and hence, $\SL_2(\Zm)\subseteq H$ by Lemma~\ref{lem:ElementaryGeneration}.
\end{proof}

\begin{theorem}
\label{thm:RankOfGL2}
For every $m\geq2$,
\[
    \dr(\GL_2(\Z_m))=\dr(\PGL_2(\Z_m))=
    \begin{cases}
        \max\{2,r(m)\}&\text{if }m\text{ is odd},\\
        \max\{2,r(m)+1\}&\text{if }m\text{ is even}.
    \end{cases}
\]
Explicit minimum generating sets for $\GL_2(\Z_m)$ are given in the proof, and the image of any minimum generating set for $\GL_2(\Z_m)$ under projectivisation is a minimum generating set for $\PGL_2(\Z_m)$.
\end{theorem}
\begin{proof}
Let $U = \Zm^\times$ and recall that $r_2(m)=r(m)$ by Remark~\ref{rem:EvenRankProjective}. 
Thus, Lemma~\ref{lem:DeterminantBounds} provides the lower bounds for both groups. 
It therefore suffices to construct generating sets of these sizes for $\GL_2(\Zm)$, since their projective images generate $\PGL_2(\Zm)$.

\smallskip
\noindent\emph{Even moduli.}
If $m=2$, then $U$ is trivial and $\GL_2(\Z_2)=\PGL_2(\Z_2)=\SL_2(\Z_2)$.
Hence, $\{E_{12},E_{21}\}$ is a minimum generating set by Corollary~\ref{cor:RankOfSLandPSL}.

Now suppose that $m>2$. Then, $r=r(m) \geq 1$ by Proposition~\ref{prop:UnitRanks}. 
So, choose a minimum generating set $u_1,\ldots,u_r$ for $U$, and consider
\begin{equation}\label{eq:EvenDimensionTwoGenerators}
    \{E_{12},L(u_1)\}\ \cup\ \{\diag(u_i,1):2\leq i\leq r\}.
\end{equation}
The first two matrices generate a subgroup containing $\SL_2(\Zm)$ by \eqref{eq:LowerRecovery}. The determinants of all the displayed matrices generate $U$, so \eqref{eq:DeterminantCriterion} shows that the set generates $\GL_2(\Zm)$. This set has $r+1=\max\{2,r+1\}$ elements.

\smallskip
\noindent\emph{Odd moduli.}
For each $t$, choose a primitive root modulo $q_t$, and let $g_t\in U$ be its lift with value $1$ in every other component.
These units generate $U$, and Proposition~\ref{prop:UnitRanks} gives $r(m)= \omega(m)$.

Let $a=g_1$, and take $b=g_2$ if $\omega(m)\geq2$ and $b=1$ otherwise.
The hypotheses of Lemma~\ref{lem:2by2Gen} are then satisfied, so
\begin{equation} \label{eq:OddDimensionTwoGenerators}
    \left\{\begin{pmatrix}a&1\\0&1\end{pmatrix},L(b)\right\}
       \ \cup\ \{\diag(g_t,1):3\leq t\leq\omega(m)\}
\end{equation}
generates a subgroup containing $\SL_2(\Zm)$. Moreover, its determinants include all the generators $g_1,\ldots,g_{\omega(m)}$ of $U$. It therefore generates $\GL_2(\Zm)$ and has at most $\max\{2,\omega(m)\}=\max\{2,r(m)\}$ elements.

In both cases, these upper bounds match the lower bounds for both $\GL_2(\Zm)$ and $\PGL_2(\Zm)$. 
Thus the displayed sets are minimum generating sets.
The equality of ranks also shows that projecting any minimum generating set of $\GL_2(\Zm)$ gives a minimum generating set of $\PGL_2(\Zm)$.
\end{proof}

\section{Matrix monoids}
\label{sec:MatrixMonoids}

For a monoid $M$ and a submonoid $G$, the \emph{relative rank of $M$ with respect to} $G$ is defined as
\[
    \dr(M:G)=\min\{|T|:T\subseteq M,\ \lanran{G\cup T}=M\}.
\]

The following lemma shows that identifying elements up to multiplication by central units does not change this number.

\begin{lemma}
\label{lem:ScalarQuotientRelativeRank}
Let $M$ be a finite monoid with unit group $G$, and let $C\leq G$ consist of elements central in $M$. 
Define $M/{\sim}$ by $x\sim y$ when $x=cy$ for some $c\in C$. Then the unit group of $M/{\sim}$ is $G/C$, and
\begin{align*}
    \dr(M/{\sim}:G/C)&=\dr(M:G),\\
    \dr(M/{\sim})&=\dr(G/C)+\dr(M:G).
\end{align*}
\end{lemma}

\begin{proof}
We begin by showing that the unit group of $M/{\sim}$ is $G/C$.
First, the image of $G$ in the quotient is isomorphic to $G/C$ and is contained in the group of units of $M/{\sim}$.
Conversely, if $[x]$ is a unit of $M/{\sim}$, then $[xy]=[1]$ for some $y\in M$, so $xy\in C\subseteq G$. 
In a finite monoid, a product is a unit only if each factor is a unit. So $x\in G$, and the unit group of $M/{\sim}$ is $G/C$.

We now consider the relative ranks. Since $G$ projects to $G/C$ and a generating set of $M$ always projects to a generating set for $M/{\sim}$, we obtain that  
\[
    \dr(M/{\sim}:G/C)\leq\dr(M:G).
\]
For the reverse inequality, suppose that $G/C$ together with $[a_1],\ldots,[a_t]$ generates $M/{\sim}$. 
Thus, for each $x \in M$, there exists a word $w$ over $G\cup\{a_1,\ldots,a_t\}$ such that $[x]=[w]$.
By the definition of $\sim$, it follows that $x=cw$ for some $c\in C$. 
Hence, $G\cup\{a_1,\ldots,a_t\}$ generates $M$ as $C\subseteq G$, so the relative ranks are equal.

Finally, by \cite[Lemma~3.1]{ASRankOfEndomorphismMonoidPartition}, for any finite monoid $N$ with unit group $H$,
\[
    \dr(N)=\dr(H)+\dr(N:H).
\]
Applying this with $N=M/{\sim}$ and $H=G/C$, and using the equality of relative ranks, gives the second equality.
\end{proof}
Hivert, Mitchell, Smith, and Wilson \cite[Section~5]{MinGens} established that
\begin{equation} \label{eq:RelativeMatrixRank}
    \dr(\Ma_n(\Z_m):\GL_n(\Z_m))=\omega(m),
\end{equation}
with minimum relative generating set
\[
    T_m=\{\diag(p,1,\ldots,1):p\text{ prime},\ p\mid m\}.
\]
The above lemma allows us to transfer this result to the projective quotient.

\begin{theorem}
For all $n,m\geq2$,
\begin{align*}
    \dr(\Ma_n(\Z_m))&=\dr(\GL_n(\Z_m))+\omega(m),\\
    \dr(\PMa_n(\Z_m))&=\dr(\PGL_n(\Z_m))+\omega(m).
\end{align*}
Adjoining $T_m$ to any minimum generating set for $\GL_n(\Z_m)$ gives a minimum generating set for $\Ma_n(\Z_m)$. Adjoining the classes of $T_m$ to any minimum generating set for $\PGL_n(\Z_m)$ gives a minimum generating set for $\PMa_n(\Z_m)$.
\end{theorem}
\begin{proof}
The formula for $\Ma_n(\Zm)$ and its minimum generating sets are established in \cite[Section~5]{MinGens}.
By applying Lemma~\ref{lem:ScalarQuotientRelativeRank} with $M=\Ma_n(\Z_m)$, $G=\GL_n(\Z_m)$, and $C=\{uI_n:u\in U\}$ we obtain the projective formula.
Moreover, the images of $T_m$ form a minimum relative generating set for the projective monoid, so adjoining them to any minimum generating set of $\PGL_n(\Z_m)$ gives a minimum generating set of $\PMa_n(\Z_m)$.
\end{proof}

Together with Theorems~\ref{thm:RankOfGLn} and~\ref{thm:RankOfGL2}, this completes
the proof of Theorem~\ref{thm:MainRank}.

\section{Arithmetic formulas and examples}
\label{sec:Consequences}

\subsection{Rank formulas}
For $m \geq 2$, substituting \eqref{eq:UnitRank} into Theorem~\ref{thm:MainRank} gives the following table of ranks, where $\ell=\omega(m)$ and $n\geq3$ in the last two columns:
\begin{equation}
\label{eq:OrdinaryRankTable}
\begin{array}{c|c|c|c|c}
    \text{condition on }m
    &\dr(\GL_2(\Z_m))&\dr(\Ma_2(\Z_m))&\dr(\GL_n(\Z_m))&\dr(\Ma_n(\Z_m))\\ \hline
    m \text{ odd}
       &\max\{2,\ell\}&\max\{\ell+2,2\ell\}
       &\max\{2,\ell\}&\max\{\ell+2,2\ell\}\\[2pt]
    2\mid m,\ 4\nmid m
       &\max\{2,\ell\}&\max\{\ell+2,2\ell\}
       &\max\{2,\ell-1\}&\max\{\ell+2,2\ell-1\}\\[2pt]
    4\mid m,\ 8\nmid m
       &\ell+1&2\ell+1&\max\{2,\ell\}
       &\max\{\ell+2,2\ell\}\\[2pt]
    8\mid m&\ell+2&2\ell+2&\ell+1&2\ell+1
\end{array}
\end{equation}
Note that the ranks of $\GL_n(\Zm)$ and $\Ma_n(\Zm)$ do not depend on the exponents of the odd primes in $m$, and are independent of $n$ for $n\geq3$.

We can now express the projective unit rank directly in terms of the prime factorisation of $m$. For an odd prime $q$, define
\[  c_q(m)=\bigl|\{p:p\text{ prime},\ p\mid m, \ p\equiv1\pmod q\}\bigr| +\mathbf{1}_{q^2\mid m},\]
where the last term is $1$ when $q^2\mid m$ and $0$ otherwise.

\begin{corollary}
For $n,m\geq2$,
\begin{equation}\label{eq:ProjectiveUnitRank}
    r_n(m)=
    \begin{cases}
        r(m)&\text{if }n \text{ is even},\\[2pt]
        \displaystyle\max_{\substack{q\mid n\\q\text{ prime}}}c_q(m)
            &\text{if }n \text{ is  odd}.
    \end{cases}
\end{equation}
\end{corollary}

\begin{proof}
The even case follows from Proposition~\ref{prop:ProjectiveUnitRank} since, in the decomposition of $U$, every $d_j$ is even.

Now suppose that $n$ is odd, and fix a prime $q\mid n$. 
By Proposition~\ref{prop:ProjectiveUnitRank}, it suffices to count the cyclic factors in the decomposition of $U$ whose orders are divisible by $q$.
Since $q$ is odd, the $2$-power component contributes nothing, as its order is a power of $2$. 
An odd-prime component $\Z_{p^k}^{\times}$ contributes a cyclic factor whose order is divisible by $q$ precisely when
\[
    q\mid p^{k-1}(p-1).
\]
This happens either when $p\equiv1\pmod q$, or when $p=q$ and $k\geq2$. These alternatives are disjoint and are counted by the two terms in $c_q(m)$. 

Thus the number of cyclic factors whose orders are divisible by $q$ is exactly $c_q(m)$, and taking the maximum gives \eqref{eq:ProjectiveUnitRank}.
\end{proof}

\begin{corollary}
\label{cor:ProjectiveRankComparison}
For even $n\geq2$,
\[
    \dr(\PGL_n(\Z_m))=\dr(\GL_n(\Z_m)),\qquad
    \dr(\PMa_n(\Z_m))=\dr(\Ma_n(\Z_m)).
\]
For odd $n\geq3$,
\begin{align*}
    \dr(\PGL_n(\Z_m))
       &=\max\left\{2,\max_{\substack{q\mid n\\q\text{ prime}}}
                                                c_q(m)\right\},
    &\dr(\PMa_n(\Z_m))
       &=\max\left\{2,
                  \max_{\substack{q\mid n\\q\text{ prime}}}c_q(m)\right\}+ \omega(m).
\end{align*}
\end{corollary}

\begin{proof}
For even $n$, Remark~\ref{rem:EvenRankProjective} gives $r_n(m)=r(m)$, so the equalities follow from Theorem~\ref{thm:MainRank}.
For odd $n\geq3$, the parity term is zero; substituting the odd case of \eqref{eq:ProjectiveUnitRank} gives the two displayed formulas.
\end{proof}

\begin{example}
\label{ex:ProjectiveRanks}
Let $m=330=2 \cdot 3\cdot5\cdot11$. Then $U = \Zm^\times \cong C_2\times C_4\times C_{10}$. Hence $U/U^3$ is trivial, whereas $U/U^4\cong C_2\times C_4\times C_2$. Thus, the resulting ranks are
\[
    \begin{array}{c|ccc}
         &n=2&n=3&n=4\\ \hline
        \dr(\GL_n(\Z_{m}))&4&3&3\\
        \dr(\PGL_n(\Z_{m}))&4&2&3\\
        \dr(\Ma_n(\Z_{m}))&8&7&7\\
        \dr(\PMa_n(\Z_{m}))&8&6&7
    \end{array}
\]
\end{example}

\begin{corollary}
\label{cor:UnboundedProjectiveRankDrop}
Let $n\geq3$ be odd and $k\geq2$. There are infinitely many odd squarefree integers $m$ with exactly $k$ prime divisors for which the natural map $\SL_n(\Z_m)\to\PGL_n(\Z_m)$ is an isomorphism.
For these moduli,
\[
    \dr(\GL_n(\Z_m))=k,\qquad
    \dr(\PGL_n(\Z_m))=2.
\]
In particular, $[E_{12}],[P(1)]$ form a minimum generating set for the projective group. The corresponding monoid ranks are
\[ \dr(\Ma_n(\Z_m))=2k,\qquad \dr(\PMa_n(\Z_m))=k+2. \]
\end{corollary}
\begin{proof}
By Dirichlet's theorem, there are infinitely many odd primes congruent to $2$ modulo $n$, since $\gcd(2,n)=1$.
Choose distinct such primes $p_1,\ldots,p_k$ and let $m=p_1\cdots p_k$.
Now, note that $\omega(m)=k$ and $c_q(m)=0$ for every prime $q\mid n$, since $m$ is squarefree and $p_i\equiv2\pmod q$ for every $i$. 
The four rank formulas therefore follow from \eqref{eq:OrdinaryRankTable} and Corollary~\ref{cor:ProjectiveRankComparison}.

Let $A\in\GL_n(\Zm)$ and put $M=\prod_{i=1}^k(p_i-1)=|U|$.
By our choice of each $p_i$, $\gcd(n,p_i-1)=1$ for every $i$, so $\gcd(n,M)=1$. Choose an integer $r$ such that $nr\equiv1\pmod M$, and set
\[
    u=\det(A)^{-r}.
\]
Every element of $U$ has order dividing $M$, so
\[
    u^n=\det(A)^{-nr}=\det(A)^{-1}.
\]
Consequently, $uA$ has determinant $1$ and represents $[A]$.

For uniqueness, suppose that $B,C\in\SL_n(\Zm)$ represent the same projective class. 
Then $B=wC$ for some $w\in U$, and taking determinants gives $w^n=1$. Since $w^M=1$ and $nr\equiv1\pmod M$, we obtain
\[
    w=w^{nr}=(w^n)^r=1.
\]
Thus $B=C$. Every invertible projective class therefore has a unique determinant-one representative, so the natural map $\SL_n(\Zm)\to\PGL_n(\Zm)$ is an isomorphism.
Since $n$ is odd, the stated minimum generating set follows from Corollary~\ref{cor:RankOfSLandPSL}.
\end{proof}

\section*{Computational tools and use of generative AI}
GAP~\cite{GAP4} and the \emph{Semigroups} package~\cite{SemigroupGAP} were used to test examples and formulate conjectures.
The OpenAI model GPT-6 Astra helped draft and structure the paper and streamline proofs.
The author has reviewed and edited the content as needed and takes full responsibility for the paper.
\bibliographystyle{plain}
\bibliography{Bib}

\end{document}